\documentclass[12pt,reqno]{amsart}
\usepackage[margin=0.8in]{geometry}
\usepackage[T1]{fontenc}
\usepackage{lmodern,microtype,amsmath,amssymb,amsthm}
\usepackage{xcolor}
\definecolor{linkblue}{HTML}{17446B}
\usepackage[colorlinks=true,linkcolor=linkblue,urlcolor=linkblue,citecolor=linkblue]{hyperref}
\hypersetup{
 pdftitle={Character degrees, generators, and exponents of finite p-groups},
 pdfauthor={Qian Yang and Yong Yang},
 pdfsubject={Sharp generator bounds and exponents of defect groups}
}

\newtheorem{theorem}{Theorem}[section]

\newtheorem{proposition}[theorem]{Proposition}
\numberwithin{equation}{section}

\newcommand{\Irr}{\operatorname{Irr}}
\newcommand{\Aut}{\operatorname{Aut}}
\newcommand{\GL}{\operatorname{GL}}
\newcommand{\Syl}{\operatorname{Syl}}
\newcommand{\expn}{\operatorname{exp}}
\newcommand{\OO}{\operatorname{O}}

\title[Character degrees, generators, and exponents]
{Character degrees, generators, and exponents\\of finite $p$-groups}
\author[Q. Yang]{Qian Yang}
\address{School of Mathematics and Statistics, Yili Normal University, Yining 839300, Xinjiang, China}
\address{Institute of Applied Mathematics, Yili Normal University, Yining 839300, Xinjiang, China}
\email{yangqian886@hotmail.com}
\author[Y. Yang]{Yong Yang\textsuperscript{*}}
\address{Department of Mathematics, Texas State University, San Marcos, Texas 78666, USA}
\email{yang@txstate.edu}\thanks{\textsuperscript{*}Corresponding author.}
\date{}

\begin{document}

\begin{abstract}
We extend Moret\'o and Navarro's defect-group exponent bound to all
odd primes: if $B$ is a $p$-block of a finite $p$-solvable group $G$
with defect group $D$, then the exponent of $D$ is at most the
$p$-part of $|G|/\chi(1)$ for every irreducible complex character
$\chi$ belonging to $B$.
For $p=2$ and $G$ solvable, the optimal bound has an additional
factor $2$. The proof uses a sharp linear bound for the minimum
number of generators of a $p$-group in terms of its order, exponent,
and largest irreducible character degree.
\end{abstract}

\maketitle

\section{Introduction}

All groups in this paper are finite, and $p$ denotes a prime.
We write $\Irr(G)$ for the set of
irreducible complex characters of a group $G$, $b(G)$ for their largest
degree, and $d(G)$ for the minimum number of generators of $G$. We
denote its center, derived subgroup, and exponent by $Z(G)$, $G'$,
and $\expn(G)$, respectively. For a $p$-group $P$, let $\Phi(P)$ be
its Frattini subgroup and let $P^p$ be the subgroup generated by the
$p$-th powers of its elements. A group is metacyclic if it has a cyclic normal subgroup with cyclic
quotient.

In a $p$-group $P$, some element has order $\expn(P)$. If
$A\leq P$ is cyclic of this order, then Frobenius reciprocity
\cite[Lemma~5.2]{Isaacs} gives
\[
 b(P)\leq |P:A|=\frac{|P|}{\expn(P)}.
\]
Since character degrees of $p$-groups are powers of $p$, there is a
unique nonnegative integer $s(P)$ such that
\begin{equation}\label{eq:def-s}
 p^{s(P)}=\frac{|P|}{\expn(P)b(P)}.
\end{equation}

Moret\'o and Navarro introduced the parameter $s(P)$ in
\cite{MoretoNavarro} to study character defects and exponents of defect
groups. For odd $p$ and $s(P)>0$, they proved
\[
 d(P)\leq 2.17\,(s(P)+2)^2
\]
\cite[Theorem~D]{MoretoNavarro}, while for $p=2$ they obtained
$d(P)\leq6(s(P)+3)^2$ \cite[Theorem~7.1]{MoretoNavarro}.
They also asked whether a $3$-group satisfies $d(P)\leq5$ when
$s(P)=1$ and $d(P)\leq10$ when $s(P)=2$, and suggested the stronger
bound $d(P)\leq4$ when $s(P)=1$; see
\cite[Section~7, Questions~1 and~2]{MoretoNavarro}.

Define
\[
 \varepsilon_p=
 \begin{cases}
 0,&p\text{ odd},\\
 1,&p=2.
 \end{cases}
\]
Our first theorem gives a sharp linear bound for every prime.

\begin{theorem}\label{thm:main}
Let $P$ be a $p$-group. Then
\[
 d(P)\leq2s(P)+2+\varepsilon_p.
\]
\end{theorem}

The bound in Theorem~\ref{thm:main} is best possible. Indeed,
Proposition~\ref{prop:sharp} constructs, for every prime $p$ and every
integer $s\geq0$, a $p$-group $P$ with $s(P)=s$ for which equality
holds.

For odd $p$, equality in Theorem~\ref{thm:main} also determines part
of the structure of $P$: if $d(P)=2s(P)+2$, then $Z(P)$ is cyclic and is contained
in every cyclic subgroup of order $\expn(P)$, while $P'$ is metacyclic.
This follows from the stronger form of Theorem~\ref{thm:main} proved in
Section~\ref{sec:generator-bound}.

For $3$-groups, Theorem~\ref{thm:main} gives $d(P)\leq4$ when
$s(P)=1$ and $d(P)\leq6$ when $s(P)=2$. Thus the questions of
Moret\'o and Navarro have sharp affirmative answers.

For odd $p$, Moret\'o and Navarro first bound the normal rank
$r(P)$, the largest rank of a normal elementary abelian subgroup
of $P$, in terms of $s(P)$ \cite[Theorem~3.3]{MoretoNavarro}. They then
apply Thompson's estimate \cite[Theorem~3.2]{MoretoNavarro},
\[
 d(P)\leq \frac{r(P)(r(P)+1)}{2},
\]
to obtain their quadratic bound. They refine the normal-rank estimate
for small $s(P)$ in \cite[Lemma~3.4]{MoretoNavarro}. Starting with a
cyclic subgroup of maximal order, we use character degrees to bound
the index of its normal closure in the centralizer of its core.
This bounds the Frattini quotient directly and gives the linear
estimate in Theorem~\ref{thm:main}. At $p=2$, the automorphism group
of a cyclic $2$-group may require two generators, which accounts for
the additional $1$.

For a group $G$, write $\OO_p(G)$ for its largest normal
$p$-subgroup, $\OO_{p'}(G)$ for its largest normal subgroup of order
prime to $p$, and $\Syl_p(G)$ for the set of its Sylow $p$-subgroups.
A group is $p$-solvable if it has a normal series whose factors are
$p$-groups or groups of order prime to $p$. The next theorem proves
both parts of \cite[Conjecture~6.7]{MoretoNavarro}, as well as the
bound proposed for $p=2$ in \cite[Section~7]{MoretoNavarro}.

\begin{theorem}\label{thm:quotient}
Let $p$ be a prime, and let $G$ be $p$-solvable if $p$ is odd and
solvable if $p=2$. Assume that $\OO_{p'}(G)\leq Z(G)$. Set
$P=\OO_p(G)$ and let $D\in\Syl_p(G)$. Then
\[
 \expn(D/P)\leq p^{s(P)+\varepsilon_p}.
\]
If $p$ is odd and equality holds, then $s(P)\leq1$.
\end{theorem}

For a positive integer $n$, let $n_p$ denote the largest power of $p$
dividing $n$, and for a $p$-block $B$ let $\Irr(B)$ denote the set of
its irreducible complex characters. Moret\'o and Navarro proved the
following defect-group exponent bound for $p\geq5$
\cite[Theorem~A]{MoretoNavarro}. Our main block-theoretic result settles
the remaining odd prime $p=3$ and gives the optimal correction at $p=2$.

\begin{theorem}\label{thm:block}
Let $p$ be a prime, and let $G$ be $p$-solvable if $p$ is odd and
solvable if $p=2$. Let $B$ be a $p$-block of $G$ with defect group
$D$. Then
\[
 \expn(D)\leq p^{\varepsilon_p}(|G|/\chi(1))_p
 \qquad\text{for every }\chi\in\Irr(B).
\]
\end{theorem}

\begin{proof}
Fix $\chi\in\Irr(B)$ and write
\[
 p^\delta=(|G|/\chi(1))_p.
\]
The reductions in \cite[proof of Theorem~6.5]{MoretoNavarro}
apply for every prime. The Fong--Reynolds correspondence reduces
to the case in which $\chi_{\OO_{p'}(G)}$ has a $G$-invariant
irreducible constituent. Fong's theorem then gives
$D\in\Syl_p(G)$, and a character-triple isomorphism reduces to the
case in which $\OO_{p'}(G)$ is central. These reductions preserve $\delta$ and the isomorphism type of the
defect group. We may therefore assume that
\[
 \OO_{p'}(G)\leq Z(G),\qquad D\in\Syl_p(G).
\]
Set
\[
 P=\OO_p(G),\qquad \expn(P)=p^e,\qquad s=s(P).
\]
By \cite[Lemma~6.2]{MoretoNavarro},
\[
 p^{e+s}=\frac{|P|}{b(P)}
 \leq (|G|/\chi(1))_p=p^\delta,
\]
so $e+s\leq\delta$. Since $P\leq D$,
\[
 \expn(D)\leq \expn(P)\expn(D/P).
\]
Theorem~\ref{thm:quotient} therefore gives
\[
 \expn(D)\leq p^{e+s+\varepsilon_p}
 \leq p^{\delta+\varepsilon_p}
 =p^{\varepsilon_p}(|G|/\chi(1))_p.\qedhere
\]
\end{proof}

For odd $p$, equality in Theorem~\ref{thm:block} already occurs for
cyclic $p$-groups. At $p=2$, the example $G=\GL_2(3)$ in
\cite[Section~1.1]{MoretoNavarro} shows that the factor $2$ cannot be
replaced by $1$. Thus the constant in Theorem~\ref{thm:block} is best
possible for every prime.

Section~\ref{sec:generator-bound} proves Theorem~\ref{thm:main} and
the structural consequences of equality.
Section~\ref{sec:quotient-bound} proves Theorem~\ref{thm:quotient}
by combining these structural conclusions with the Hall--Higman
minimal polynomial bounds.
Section~\ref{sec:sharpness} gives equality examples for
Theorem~\ref{thm:main} at every prime and discusses sharpness in
Theorem~\ref{thm:quotient}.

\section{Character degrees and generators of \texorpdfstring{$p$}{p}-groups}\label{sec:generator-bound}

The following form of Theorem~\ref{thm:main} includes the
structural consequences of equality for odd $p$.

\begin{theorem}\label{thm:main-strong}
Let $P$ be a $p$-group. Then
\[
 d(P)\leq2s(P)+2+\varepsilon_p.
\]
If $p$ is odd and $d(P)=2s(P)+2$, then $Z(P)$ is cyclic and is
contained in every cyclic subgroup of order $\expn(P)$. Moreover,
$P'$ is metacyclic.
\end{theorem}

\begin{proof}
If $P=1$, then $d(P)=s(P)=0$ and the assertions hold. Assume
that $P\neq1$, and write $s=s(P)$. Let
$A=\langle x\rangle$ be an arbitrary cyclic subgroup of $P$ of
order $\expn(P)$. Define
\[
 N=\bigcap_{g\in P}A^g,\qquad
 M=\langle A^g\mid g\in P\rangle,\qquad K=C_P(N).
\]
Thus $N$ and $M$ are the core and the normal closure of $A$ in
$P$, respectively. Conjugation by $P$ permutes the subgroups $A^g$,
so $N$ and $M$ are normal in $P$. Since $N\leq A$, it is cyclic.
Every conjugate $A^g$ contains $N$ and is cyclic, so it centralizes
$N$. Consequently,
\[
 M\leq K,\qquad N\leq Z(K).
\]
Since $K=C_P(N)$, conjugation gives
\[
 P/K\hookrightarrow\Aut(N).
\]
Let $r=d(P/K)$. If $p$ is odd, $\Aut(N)$ is cyclic, so $r\leq1$.
For $p=2$, the automorphism group is cyclic when $|N|\leq4$.
If $|N|=2^n$ with $n\geq3$, then
\[
 \Aut(N)\cong C_2\times C_{2^{n-2}}.
\]
A subgroup of a product of two cyclic groups has a cyclic kernel
and cyclic image under projection onto either factor, so it is
generated by at most two elements. Therefore, in all cases,
\[
 r\leq1+\varepsilon_p.
\]

We claim that $|K:M|\leq p^{2s}$. The subgroups $A\cap A^g$
form a finite chain, since they are subgroups of the cyclic
$p$-group $A$. Their intersection is $N$, so the smallest member
equals $N$. Choose $g\in P$ with $A\cap A^g=N$. Since the set
$AA^g$ is contained in $M$,
\[
 |M|\geq |AA^g|
 =\frac{|A|\,|A^g|}{|A\cap A^g|}
 =\frac{\expn(P)^2}{|N|}.
\]

Choose $\chi\in\Irr(P)$ with $\chi(1)=b(P)$, and let
$\theta\in\Irr(K)$ be a constituent of $\chi_K$. By Frobenius
reciprocity \cite[Lemma~5.2]{Isaacs},
\[
 b(P)\leq |P:K|\,\theta(1)\leq |P:K|\,b(K).
\]
By \cite[Corollary~2.30]{Isaacs} and $N\leq Z(K)$,
\[
 b(K)^2\leq |K:Z(K)|\leq |K:N|.
\]
Hence
\begin{equation}\label{eq:centralizer-degree-chain}
\begin{aligned}
 \expn(P)^2b(P)^2
 &\leq |M||N|\,b(P)^2\\
 &\leq |M||N|\,|P:K|^2b(K)^2\\
 &\leq |M||N|\,|P:K|^2|K:Z(K)|\\
 &\leq |M||N|\,|P:K|^2|K:N|\\
 &=|M|\,|P:K|^2|K|\\
 &=\frac{|P|^2}{|K:M|}.
\end{aligned}
\end{equation}
By \eqref{eq:def-s}, $\expn(P)\,b(P)=|P|/p^s$. Thus
\eqref{eq:centralizer-degree-chain} gives
\[
 \frac{|P|^2}{p^{2s}}\leq\frac{|P|^2}{|K:M|},
 \qquad\text{and hence}\qquad |K:M|\leq p^{2s}.
\]

Write $\Phi=\Phi(P)=P^pP'$. For each $h\in P$,
$x^h=x[x,h]$ and $[x,h]\in P'\leq\Phi$, so all conjugates of
$x$ have the same image in $P/\Phi$. Since $M$ is generated by
these conjugates,
\[
 M\Phi/\Phi=\langle x\Phi\rangle.
\]
Thus $M\Phi/\Phi$ is cyclic; as $P/\Phi$ is elementary
abelian, it has order at most $p$. Hence
\[
 |M:M\cap\Phi|=|M\Phi:\Phi|\leq p.
\]
Also,
\[
 \Phi(P/K)=(P/K)^p(P/K)'=P^pP'K/K=\Phi K/K.
\]
Therefore
\[
 (P/K)/\Phi(P/K)\cong P/\Phi K.
\]
Since $r=d(P/K)$, Burnside's basis theorem gives
\[
 |P:\Phi K|=p^r,
 \qquad
 |P:\Phi|=p^{d(P)}.
\]
Hence
\[
 |K:K\cap\Phi|
 =|K\Phi:\Phi|
 =\frac{|P:\Phi|}{|P:K\Phi|}
 =p^{d(P)-r}.
\]
Since $M\cap\Phi\leq K\cap\Phi$, these bounds give
\begin{equation}\label{eq:generator-frattini-chain}
\begin{aligned}
 p^{d(P)-r}
 &=|K:K\cap\Phi|\\
 &\leq |K:M\cap\Phi|\\
 &=|K:M|\,|M:M\cap\Phi|\\
 &\leq p\,|K:M|\\
 &\leq p^{2s+1}.
\end{aligned}
\end{equation}
Thus
\[
 d(P)\leq2s+1+r\leq2s+2+\varepsilon_p.
\]

Suppose now that $p$ is odd and $d(P)=2s+2$. Since $r\leq1$,
the bound $d(P)\leq2s+1+r$ forces $r=1$. The first and last terms
of \eqref{eq:generator-frattini-chain} are therefore equal, so
equality holds throughout. Its last inequality gives
$|K:M|=p^{2s}$. Its first inequality gives
$|K:K\cap\Phi|=|K:M\cap\Phi|$; since
$M\cap\Phi\leq K\cap\Phi$, this implies
\[
 K\cap\Phi=M\cap\Phi.
\]
The first and last terms of \eqref{eq:centralizer-degree-chain}
are now also equal, since $\expn(P)^2b(P)^2=|P|^2/p^{2s}$.
Equality in its first inequality gives $\expn(P)^2=|M||N|$.
Equality in $|K:Z(K)|\leq|K:N|$, together with $N\leq Z(K)$,
gives $Z(K)=N$. Thus
\[
 |M|=\frac{\expn(P)^2}{|N|},\qquad Z(K)=N.
\]
Every element of $Z(P)$ belongs to $K$ and centralizes $K$, so
\[
 Z(P)\leq Z(K)=N\leq A.
\]
Since $A$ was an arbitrary cyclic subgroup of order $\expn(P)$, the
center $Z(P)$ is contained in every such subgroup and is cyclic.
For the element $g$ chosen above,
\[
 |AA^g|=\frac{\expn(P)^2}{|N|}=|M|,
\]
and $AA^g\subseteq M$ therefore gives $M=AA^g$.

The quotient $P/K$ is cyclic, so $P'\leq K$. Also $P'\leq\Phi$,
and hence
\[
 P'\leq K\cap\Phi=M\cap\Phi\leq M.
\]
For odd $p$, a $p$-group that is the product of two cyclic
subgroups is metacyclic by \cite[Satz~III.11.5]{Huppert}. Thus
$M=AA^g$ is metacyclic. Let $B$ be a cyclic normal subgroup of $M$
such that $M/B$ is cyclic. Then $B\cap P'$ is cyclic and normal
in $P'$, and
\[
 P'/(B\cap P')\cong P'B/B\leq M/B
\]
is cyclic. Thus $P'$ is metacyclic.
\end{proof}

\section{Exponents of Sylow quotients in \texorpdfstring{$p$}{p}-solvable groups}\label{sec:quotient-bound}

\begin{proof}[Proof of Theorem~\ref{thm:quotient}]
Let $Z=\OO_{p'}(G)$. Since $Z$ is central, the preimage in $G$
of $\OO_p(G/Z)$ is the direct product of $Z$ and its unique
Sylow $p$-subgroup. This Sylow subgroup is normal in $G$, so
\[
 \OO_p(G/Z)=PZ/Z\cong P.
\]
Factoring out $Z$ therefore preserves the isomorphism types of
$P$ and $D/P$. We may assume that $\OO_{p'}(G)=1$.

Set $H=G/P$ and $V=P/\Phi(P)$. By
\cite[Lemma~1.2.5]{HallHigman}, $H$ acts faithfully on $V$.
Also $\OO_p(H)=1$ and $D/P\in\Syl_p(H)$. Write
$s=s(P)$ and $\expn(D/P)=p^a$. The space $V$ has dimension
$d(P)$ over $\mathbb F_p$.

\emph{The prime two.} Assume that $p=2$. If $a\leq1$, the bound
is immediate. For $a\geq2$, \cite[Theorem~2.1.1 and its
corollary]{HallHigman} and Theorem~\ref{thm:main} give
\[
 3\cdot2^{a-2}\leq d(P)\leq2s+3.
\]
If $s\geq1$ and $a\geq s+2$, this contradicts
$3\cdot2^s>2s+3$. Thus $a\leq s+1$ for $s\geq1$.

It remains to consider $s=0$. Then $\dim V=d(P)\leq3$. If
$a\geq2$, then $H$ contains an element of order $4$. Its minimal
polynomial on $V$ has degree at most $3$. In the characteristic-two
case of Hall--Higman, this is precisely the exceptional case in
\cite[Theorem~2.1.1]{HallHigman}, which can occur only when a
Sylow $3$-subgroup of $H$ is nonabelian. However,
$H\leq\GL_3(2)$ and
\[
 |\GL_3(2)|=(2^3-1)(2^3-2)(2^3-2^2)=168,
\]
so every $3$-subgroup of $H$ has order at most $3$ and is therefore
abelian. This contradiction gives $a\leq1$ when $s=0$.

\emph{Odd primes.} Assume that $p$ is odd. If $s=0$, then
$P\in\Syl_p(G)$ by \cite[Corollary~4.5]{MoretoNavarro}, so $a=0$.
For $s\geq1$ and $a\geq1$, the group $H$ contains an element
of order $p^a$. By \cite[Theorem~2.1.1 and its corollary]{HallHigman},
its minimal polynomial on $V$ has degree at least
$(p-1)p^{a-1}$. Since the degree of the minimal polynomial of a
linear transformation does not exceed the dimension of the underlying
space, and $\dim V=d(P)$, Theorem~\ref{thm:main} gives
\begin{equation}\label{eq:quotient-dimension}
 (p-1)p^{a-1}\leq d(P)\leq2s+2.
\end{equation}
If $a>s$, then
\[
 (p-1)p^{a-1}\geq2\cdot3^s>2s+2
 \qquad(s\geq1),
\]
a contradiction. Hence $a\leq s$.

This proves the required exponent bound for odd $p$. To prove the
second part of Moret\'o--Navarro's Conjecture~6.7, we must also analyze
when equality $a=s$ can occur. The cases $s=0$ and $s=1$ are allowed,
so suppose that $a=s\geq2$. By \eqref{eq:quotient-dimension},
\[
 (p-1)p^{s-1}\leq2s+2.
\]
For $s\geq3$, the left-hand side is at least
$2\cdot3^{s-1}>2s+2$, while for $s=2$ and $p\geq5$ it is at
least $20>6$. Thus the only remaining case is
\[
 p=3,\qquad s=a=2,\qquad d(P)=6.
\]
Let $g\in H$ have order $9$. The kernel of the action of $H$
on the direct sum of the composition factors of $V$ is a normal
$3$-subgroup: its matrices are block unitriangular with respect
to a basis adapted to a composition series. Since $\OO_3(H)=1$,
this kernel is trivial. Thus $g$ has order $9$ on some
composition factor $W$. The image of $H$ on $W$ is $3$-solvable and has trivial
$3$-core, since a normal $3$-subgroup of an irreducible linear group
in characteristic three acts trivially. By
\cite[Theorem~2.1.1 and its corollary]{HallHigman},
$\dim W\geq6=\dim V$. Therefore $V$ is irreducible.

By Theorem~\ref{thm:main-strong}, $d(P')\leq2$, and $Z(P)$ is
cyclic and lies in every cyclic subgroup of order $\expn(P)$.
Let $C=C_G(P')$, which is normal in $G$. Suppose that $C$ acts
trivially on $V$. Since $H$ acts faithfully, $C\leq P$.
Let $K$ be the kernel of the action of $G$ on $P'/\Phi(P')$.
Then $K/C$ is a $3$-group by \cite[Satz~III.3.18]{Huppert}.
Hence $K$ is a normal $3$-subgroup of $G$, so $K\leq P$.
Consequently, $H=G/P$ is a quotient of
\[
 G/K\leq\GL_{d(P')}(3).
\]
Since $d(P')\leq2$ and $|\GL_2(3)|_3=3$, this contradicts
the existence of $g$.

Thus $C$ acts nontrivially on $V$, and
$[P,C]\Phi(P)/\Phi(P)$ is a nonzero $G$-invariant subspace.
Irreducibility gives $[P,C]\Phi(P)=P$, and Burnside's basis
theorem gives $[P,C]=P$. Since $C$ centralizes $P'$ and
$[P',P]\leq P'$, the three-subgroup lemma yields
$[[P,C],P']=1$. Therefore $P'\leq Z(P)$.

Write $\expn(P)=3^e$, let $m=3^{e-1}$, and let $U$ be the
subgroup of order $3$ in $Z(P)$. If $x\in P$ has order less
than $3^e$, then $x^m=1$; otherwise $Z(P)\leq\langle x\rangle$
implies $x^m\in U$. Thus $x^m\in U$ for every $x\in P$.
As $P$ has class at most two,
\[
 [x,y]^m=[x^m,y]=1
 \qquad(x,y\in P).
\]
Since $m$ is odd, $m\mid\binom m2$, and the power formula gives
\[
 (xy)^m=x^my^m[y,x]^{\binom m2}=x^my^m.
\]
Hence $x\mapsto x^m$ is a surjective homomorphism from $P$ onto
$U$. Its kernel is characteristic of index $3$ and contains
$\Phi(P)$, giving a $G$-invariant subspace of $V$ of dimension
$5$. This contradicts irreducibility and shows that equality $a=s$ can occur
only when $s\leq1$.

\end{proof}

\section{Sharpness and examples}\label{sec:sharpness}

We first show that the bound in Theorem~\ref{thm:main} is sharp for
every prime.

\begin{proposition}\label{prop:sharp}
Let $p$ be a prime and let $s$ be a nonnegative integer. There is a $p$-group $P$ such that
\[
 s(P)=s,\qquad d(P)=2s+2+\varepsilon_p.
\]
\end{proposition}

\begin{proof}
Write $\varepsilon=\varepsilon_p$ and let
\[
 D=\langle a\rangle\times\langle x_1\rangle\times\cdots
 \times\langle x_s\rangle
 \cong C_{p^{2+\varepsilon}}\times C_p^s,
 \qquad z=a^{p^{1+\varepsilon}}.
\]
Thus $|z|=p$. If $p$ is odd, let
\[
 H=\langle c,y_1,\ldots,y_s\rangle\cong C_p^{s+1}
\]
act on $D$ by
\[
 a^c=az,\qquad x_i^{y_i}=x_i z,
\]
with all other generator actions trivial. If $p=2$, let
\[
 H=\langle b,c,y_1,\ldots,y_s\rangle\cong C_2^{s+2}
\]
act by
\[
 a^b=a^{-1},\qquad a^c=az=a^5,\qquad x_i^{y_i}=x_i z,
\]
again with all other generator actions trivial. These automorphisms commute,
have order $p$, and fix $z$. Set
\[
 P=D\rtimes H.
\]
Then
\[
 |P|=p^{2s+3+2\varepsilon}.
\]

Suppose first that $p$ is odd. All commutators lie in
$\langle z\rangle$, while $[a,c]=z$, so $P'=\langle z\rangle$.
The group has class two, and the class-two power formula gives
$P^p=\langle a^p\rangle=\langle z\rangle$. Hence
\[
    \Phi(P)=\langle z\rangle,\qquad \exp(P)=p^2.
\]

Let $p=2$. Every element has the form $dh$ with $d\in D$ and
$h\in H$, and $(dh)^2=dd^h$. The $x_i$-components cancel in
this product, and the remaining power of $a$ is even. Hence
$(dh)^2\in\langle a^2\rangle$ and $\exp(P)=8$.
Moreover, $P/\langle a^2\rangle$ is elementary abelian,
while $[a,b]=a^{-2}$ generates $\langle a^2\rangle$. Thus
\[
    \Phi(P)=\langle a^2\rangle.
\]
In both cases,
\[
    |\Phi(P)|=p^{1+\varepsilon},
\]
and Burnside's basis theorem gives
\[
    d(P)=2s+2+\varepsilon.
\]

Choose $\lambda\in\Irr(D)$ such that $\lambda(a)$ has order
$p^{2+\varepsilon}$ and $\lambda(x_i)=1$ for all $i$.
If $h\in H$ fixes $\lambda$, evaluating on the $x_i$ shows that
all $y_i$-components of $h$ are trivial, since $\lambda(z)$ has
order $p$. Since $\lambda$ is faithful on $\langle a\rangle$,
evaluating on $a$ then forces the remaining component to be trivial
for odd $p$. For $p=2$, the four automorphisms generated by $b$ and
$c$ send $a$ to the four distinct odd powers of $a$, so again
$h=1$. Thus the inertia subgroup of $\lambda$ is $D$, and the
Clifford correspondence \cite[Theorem~6.11]{Isaacs} gives
\[
 \lambda^P\in\Irr(P),\qquad
 \lambda^P(1)=|H|=p^{s+1+\varepsilon}.
\]
Hence $b(P)=p^{s+1+\varepsilon}$, and consequently $s(P)=s$.
\end{proof}

For $p=3$ and $s=1,2$, Proposition~\ref{prop:sharp} gives groups
with $d(P)=4,6$, respectively. Thus the bounds $d(P)\leq4$ for
$s(P)=1$ and $d(P)\leq6$ for $s(P)=2$ are both attained.

We next give two examples illustrating Theorem~\ref{thm:quotient}
at $p=3$. The bound $\expn(D/P)\leq3^{s(P)}$ is attained when
$s(P)=1$, while the stronger bound
$\expn(D/P)\leq3^{s(P)-1}$ for $s(P)\geq2$ is attained when
$s(P)=2$.
For an elementary abelian group $P$
of order $3^n$, with $n\geq1$, we have $b(P)=1$ and
$\expn(P)=3$, so $s(P)=n-1$.
For the first example, take $P=C_3^2$ and
$G=P\rtimes\GL_2(3)$ with the natural action. Then $s(P)=1$ and
$\expn(D/P)=3=3^{s(P)}$ for $D\in\Syl_3(G)$.
For the second, let $P$ be the additive group of the deleted
permutation module
\[
 V=\{(v_1,v_2,v_3,v_4)\in\mathbb F_3^4:
        v_1+v_2+v_3+v_4=0\}.
\]
The symmetric group $S_4$ acts by permuting the coordinates.
Let $G=P\rtimes S_4$.
The space $V$ has dimension three. Since $4=1$ in $\mathbb F_3$,
the only constant vector in $V$ is zero, and
$\mathbb F_3^4=V\oplus\langle(1,1,1,1)\rangle$.
As $S_4$ fixes the constant vectors and acts faithfully on
$\mathbb F_3^4$, its action on $V$ is faithful. For $D\in\Syl_3(G)$, we have $s(P)=2$ and
$\expn(D/P)=3=3^{s(P)-1}$.
In both examples, let $H$ denote the complement. Then $H$ is solvable,
$\OO_3(H)=1$, and $|H|_3=3$; for $H=\GL_2(3)$, this follows from
$H/Z(H)\cong S_4$. Hence $\OO_3(G)=P$ and $|D/P|=3$. If
$N\unlhd G$ is a $3'$-group, then $[N,P]=1$. Since the action of $H$
on $P$ is faithful, $C_G(P)=P$, so $N=1$. Thus $\OO_{3'}(G)=1$.

\section*{Acknowledgements}
The second author was partially supported by Simons Foundation Award
No.~918096. OpenAI's ChatGPT was used for mathematical exploration
and editorial assistance. The authors checked the final arguments
and are responsible for the contents of the paper.

\section*{Disclosure Statement}
The authors declare no conflict of interest.

\section*{Data Availability Statement}
No data sets were generated or analysed in this study.

\end{document}